\documentclass[11pt]{article}
\usepackage{amsthm, amsmath, amssymb, amsfonts, url, booktabs, tikz, setspace, fancyhdr, bm}
\usepackage{geometry}
\usepackage{enumerate}
\usepackage[shortlabels]{enumitem}
\usepackage[babel]{microtype}
\usepackage[english]{babel}
\usepackage{comment}
\usepackage{bbm}
\usepackage{bm}
\usepackage{csquotes}
\usepackage{mathabx}
\usetikzlibrary{calc, angles, quotes, intersections}
\usepackage{graphicx}
\usepackage{float}
\usepackage{xcolor}
\counterwithin{figure}{section}

\newtheorem{theorem}{Theorem}[section]

\newtheorem{lemma}[theorem]{Lemma}

\newtheorem{conj}[theorem]{Conjecture}

\theoremstyle{definition}

\newlist{Case}{enumerate}{2}
\setlist[Case, 1]{%
   label={\bfseries Case \arabic*.},
   labelindent=1em,labelwidth=1.3cm,labelsep*=1em,leftmargin=!
}
\setlist[Case, 2]{%
   label={\bfseries Subcase \arabic{Casei}.\arabic*.},
   labelindent=-1em,labelwidth=1.3cm,labelsep*=1em,leftmargin=!
}

\newcommand{\V}[1]{\bm{#1}}

\usepackage{hyperref}

\usepackage[capitalise]{cleveref}

\crefname{prop}{proposition}{propositions}
\Crefname{prop}{Proposition}{Propositions}
\crefname{claim}{claim}{claims}
\Crefname{claim}{Claim}{Claims}
\crefname{cor}{corollary}{corollaries}
\Crefname{cor}{Corollary}{Corollaries}
\crefname{defn}{definition}{definitions}
\Crefname{defn}{Definition}{Definitions}

\newcommand{\eps}{\varepsilon}

\newcommand{\R}{\mathbb{R}}

\title{The Szabó–Tardos Problem on 2-dimensional Erdős–Szekeres Theorem}
\author{Haitao Cao\thanks{School of Mathematical Sciences, Zhejiang University}}

\date{}

\begin{document}
\maketitle
\begin{abstract}
For an integer $n\ge 1$, let $m(n,2)$ be the minimum,
over all sequences of $n$ planar vectors with
distinct entries in each coordinate, of the largest size of a
subsequence avoiding one of the four sign patterns of
pairwise coordinate differences.
It is known that $m(n,2)=\Omega(n^{1/2})$
and $m(n,2)=O(n^{5/8})$.
Answering an old question of Szabó and Tardos, we show that \(\dfrac{m(n,2)}{\sqrt{n}}\to \infty\) as \(n \to \infty\).
Our proof combines Dilworth's theorem
with graph removal lemma.
\end{abstract}

\section{Introduction}
Let $\V{v}_1,\ldots,\V{v}_n \in \R^d $ be a sequence of real vectors. Throughout this paper, we assume
that no two vectors in a sequence have equal
corresponding coordinates. We write $v_i^{(k)}$ for the $k$-th coordinate of $\V{v}_i$. For any two vectors $\V{v}_i, \V{v}_j$ with $1 \le i < j \le n$, we define the sign pattern of the pair $(\V{v}_i, \V{v}_j)$ as $s(i,j) = \bigl( \operatorname{sgn}(v_j^{(1)} - v_i^{(1)}), \ldots, \operatorname{sgn}(v_j^{(d)} - v_i^{(d)}) \bigr) \in \{+,-\}^d $. For a subset $I \subseteq [ n ] $ and a vector $\sigma \in \{-,+\}^d$ we say that $I$ is $\sigma-$free, if there are no $ i < j \in I$, such that $s(i, j) = \sigma.$ Let \(m(n,d)\) be the largest integer \(m\) such that every sequence of \(n\) vectors in \(\mathbb R^d\) in general position admits a \(\sigma\)-free subset \(I\subseteq[n]\) of size at least \(m\), for some \(\sigma\in\{+,-\}^d\).

The classic theorem of Erdős–Szekeres~\cite{Erdos1935} states that every sequence of \(n\) distinct real numbers contains a monotone subsequence of length at least \(\lceil\sqrt n\rceil\), giving the bound \(m(n,1)=\Theta(\sqrt{n})\). This result has promoted the development of extremal set theory, Ramsey theory, and the theory of partially ordered sets. Kruskal~\cite{Kruskal1953} and Siders~\cite{Sider1999}  extended the study of monotone subsequences to higher-dimensional spaces. Chvátal and Komlós~\cite{Chvátal&Komlós1971} investigated monotonicity problems in directed graphs. More recently, Linial and Simkin~\cite{Linial&Simkin2018} established an analogue of the Erdős–Szekeres theorem for high-dimensional permutations.

In 2001, Szabó and Tardos~\cite{Szabó&Tardos2001} studied the high-dimensional generalization of the Erdős–Szekeres theorem and formally defined \(m(n,d)\) as above. They investigated the upper and lower bounds for \(m(n,d)\), establishing that
\[
\lceil\sqrt{n}\rceil\le m(n,d)=O(n^{e_d}),
\]
where $ e_d=1-\max_{1\le i\le d+1} \frac{1}{i2^d}\sum_{j=0}^{i-1}\binom{d}{j}.$
The lower bound follows directly from the classical Erdős–Szekeres theorem, while the upper bound was obtained through geometric constructions and lexicographic products. In particular, for \(d=2\), they proved $\sqrt{n}\le m(n,2)=O(n^{5/8}).$
Subsequent research has established connections between Szabó–Tardos problems, color-avoiding directed paths and related Ramsey problems. For further details, we refer the reader to the works of Loh, Tidor, Wang and Yang, Gowers and Long, Mulrenin, Pohoata and Zakharov, as well as Fox, Sudakov and Wigderson~\cite{FoxSudakovWigderson2025,GowersLong2021,Loh2015,MulreninPohoataZakharov2025,TidorWangYang2016}.

Szabó and Tardos~\cite{Szabó&Tardos2001} believed that the classical square-root lower bound is not asymptotically optimal and proposed the following conjecture.
\begin{conj}\label{conj:ST}
$m(n,2)=\omega(\sqrt n)$, or equivalently,
$\lim_{n\to\infty}\frac{m(n,2)}{\sqrt n}=\infty$.
\end{conj}
Tidor, Wang, and Yang~\cite{TidorWangYang2016} later suggested that $m(n,2)$ should be substantially larger than $\sqrt n$. Motivated by these observations and inspired by Loh's work~\cite{Loh2015}, we establish a super-square-root lower bound for \(m(n,2)\) using Dilworth's theorem~\cite{Dilworth1950} and the graph removal lemma~\cite{Fox2013,Fox2011}, thereby resolving the Szabó–Tardos conjecture.

\begin{theorem}\label{thm:main}
$m(n,2)=\Omega\left(\sqrt n\exp(c\log^*n)\right)$, where $\log^*$ denotes the iterated logarithm and
$c>0$ is an absolute constant.
\end{theorem}

\section{Proof of Theorem~\ref{thm:main}}
We briefly describe the main ideas of our proof. We first introduce four partial orders on the index set of the given sequence, under which the problem of finding a sign-pattern-free subset becomes that of finding a large antichain. By Dilworth's theorem~\cite{Dilworth1950}, each partial order gives rise to a chain decomposition. The key idea is to study the joint constraints imposed by the four chain decompositions rather than considering them separately. Inspired by Loh's graph-theoretic approach~\cite{Loh2015}, we encode the intersections of these chains in a four-partite graph. By analyzing the structural constraints on chain intersections, we show that this graph contains many pairwise edge-disjoint copies of $K_4$ but relatively few copies of $K_4$ in total. This allows us to apply the graph removal lemma to obtain a super-square-root lower bound for $m(n,2)$, thereby resolving the Szabó--Tardos conjecture.

\subsection{Structural Properties of Chains}
We first introduce four sign patterns \(A=(+,+), B=(+,-), C=(-,+), D=(-,-).\) For each $\sigma \in \{A,B,C,D\}$, define a strict partial order $\prec_{\sigma}$ on $[n]$ by \( i\prec_{\sigma} j\) if and only if \(i<j\text{ and }s(i,j)=\sigma.\) The transitivity of $\prec_{\sigma}$ follows immediately from the definition of the sign pattern. Moreover, the $\sigma$-free subsets of $[n]$ are precisely
the antichains of the partial order $([n],\prec_\sigma)$.

For the given sequence
$\V{v}_1,\ldots,\V{v}_n$, let
\[
t=\max_{\sigma\in\{A,B,C,D\}}
\max\{|I|:I\subseteq[n]
\text{ is }\sigma\text{-free}\}.
\]
Thus, each of the four partial orders has width at most $t$.
Dilworth's theorem~\cite{Dilworth1950} states that a finite
partially ordered set of width $m$ can be partitioned into
$m$ pairwise disjoint chains. Therefore, for each
$\sigma\in\{A,B,C,D\}$, the set $[n]$ can be partitioned
into at most $t$ pairwise disjoint chains of type $\sigma$.
By adding empty chains if necessary, we can assume that
each of the four chain families contains exactly $t$ chains.
Denote the four families of chains corresponding to
$\sigma=A,B,C,D$ by $\mathcal A,\mathcal B,\mathcal C,\mathcal D$.

We first analyzed the relations between chains from different chain families and obtained Lemmas ~\ref{lem:intersection}, and ~\ref{lem:fourchains}.

\begin{lemma}\label{lem:intersection}
Any two chains of distinct types have at most one common index.
\end{lemma}

\begin{proof}
Suppose that two chains of distinct types
$\sigma$ and $\tau$ contain two indices
$i<j$. Since $i,j$ belong to the chain of
type $\sigma$, we have $s(i,j)=\sigma$.
Similarly, since they belong to the chain
of type $\tau$, we have $s(i,j)=\tau$.
This contradicts $\sigma\ne\tau$.
\end{proof}

As a warm-up, we show that Lemma~\ref{lem:intersection}
already gives the classical square-root lower bound.
Consider the map $i\mapsto (A(i),B(i))$, where $A(i)$
and $B(i)$ are the unique chains in $\mathcal A$ and
$\mathcal B$ containing $i$, respectively. By
Lemma~\ref{lem:intersection}, this map is injective.
Since each family contains at most $t$ chains, we have
$n\le t^2$, and hence
\(m(n,2)\ge\lceil\sqrt n\rceil.\)
In dimension one, the same argument applied to increasing
and decreasing chains yields the classical Erdős--Szekeres
theorem. Note that the argument above uses only the
intersection properties of two chain families.
To improve the square-root lower bound, we next study
the joint intersection properties of all four chain families.

\begin{lemma}\label{lem:fourchains}
Let $A_0\in\mathcal A$, $B_0\in\mathcal B$,
$C_0\in\mathcal C$, and $D_0\in\mathcal D$.
These four chains cannot have six distinct
pairwise intersection indices.
\end{lemma}

\begin{proof}
Suppose, for a contradiction, that the four chains have
six distinct pairwise intersection indices, denoted by
\[
\begin{aligned}
\{a\}&=A_0\cap B_0,&
\{b\}&=A_0\cap C_0,&
\{c\}&=A_0\cap D_0,\\
\{d\}&=B_0\cap C_0,&
\{e\}&=B_0\cap D_0,&
\{f\}&=C_0\cap D_0.
\end{aligned}
\]

We first consider the chains $A_0,B_0,C_0$,
with pairwise intersection indices $a,b,d$.
Suppose that $a<b$. We claim that $a<d<b$.
If $d<a$, then $d<a<b$. Since $d,a\in B_0$
and $a,b\in A_0$, we have
$v_d^{(1)}<v_a^{(1)}<v_b^{(1)}$.
However, $d,b\in C_0$ and $d<b$ imply
$v_d^{(1)}>v_b^{(1)}$, which leads to a contradiction.
If $b<d$, then $a<b<d$. Since $a,b\in A_0$,
$b,d\in C_0$, and $a,d\in B_0$, the second
coordinates satisfy
$v_a^{(2)}<v_b^{(2)}<v_d^{(2)}<v_a^{(2)}$,
again a contradiction. Thus $a<d<b$.

The case $b<a$ and the other three triples of chains
can be treated in the same way. Therefore, the order
of the intersection indices for each triple is given
by the following table, up to reversal:
\[
\begin{array}{c|c}
\text{Chain types} & \text{Order of intersections}\\
\hline
ABC & a<d<b\\
ABD & a<c<e\\
ACD & b<c<f\\
BCD & e<d<f
\end{array}
\]

It follows that $d$ lies between $a$ and $b$ and
between $e$ and $f$, while $c$ lies between $a$ and $e$
and between $b$ and $f$. By reversing the order of the
sequence and negating both coordinates if necessary,
we may assume $a<d<b$. These conditions imply 
\(a<c<e, f<d<e, f<c<b.\)
Indeed, if $e<c<a$, then $e<c<a<d<b$ and hence
$e<d<f$, contradicting that $c$ lies between $b$ and $f$.
Similarly, if $e<d<f$, then $c<e<d<b$ and $c<f$,
again a contradiction.

By the sign patterns of the chains $C_0,B_0,D_0$,
and $A_0$, we have \(v_b^{(1)}<v_d^{(1)}<v_e^{(1)} <v_c^{(1)}<v_b^{(1)},\) which leads to a contradiction.
\end{proof}

\subsection{The four-partite intersection graph}

We define a simple four-partite graph $G=(V,E)$ with
vertex set
\(V=\mathcal A\sqcup\mathcal B\sqcup\mathcal C\sqcup\mathcal D\), where $\sqcup$ denotes the disjoint union, so that chains
from different families are treated as distinct vertices
even if they consist of the same indices.
and edge set
\[
E=\bigl\{\{X,Y\}: X,Y\in V \text{ belong to distinct chain families
and } X\cap Y\ne\emptyset\bigr\}.
\]
Since each chain family contains exactly $t$ chains,
we have $|V|=4t$. For each $i\in[n]$, let $A(i)$,
$B(i)$, $C(i)$, and $D(i)$ denote the unique chains
containing $i$ in $\mathcal A$, $\mathcal B$,
$\mathcal C$, and $\mathcal D$, respectively.

\begin{lemma}\label{lem:disjointK4}
The graph $G$ contains $n$ pairwise edge-disjoint
copies of $K_4$.
\end{lemma}

\begin{proof}
For each $i\in[n]$, the four chains $A(i), B(i), C(i)$,
and $D(i)$ all contain the index $i$. Hence they are
pairwise adjacent and form a copy $Q_i$ of $K_4$.
Thus, $Q_1,\ldots,Q_n$ are pairwise edge-disjoint.
Indeed, if $Q_i$ and $Q_j$, where $i\ne j$, share
an edge, then two chains of distinct types contain
both $i$ and $j$, which contradicts
Lemma~\ref{lem:intersection}.
\end{proof}

\begin{lemma}\label{lem:K4count}
The number of copies of $K_4$ in $G$ is at most
$4nt\le 4t^3$.
\end{lemma}

\begin{proof}
Every copy of $K_4$ in $G$ corresponds to four
pairwise intersecting chains, one from each family.
By Lemma~\ref{lem:fourchains}, at least three of
these chains have a common index $i\in[n]$.
We count such copies of $K_4$ by first choosing
the three chain types, then their common index,
and finally the remaining chain.

There are $\binom{4}{3}=4$ choices for the three
chain types, $n$ choices for their common index,
and at most $t$ choices for the remaining chain.
Since an index determines a unique chain in each
of the four partitions, every copy of $K_4$ is
counted at least once. Therefore, the number of
copies of $K_4$ in $G$ is at most $4nt$.
Since $n\le t^2$, this number is at most $4t^3$.
\end{proof}

\subsection{Proof of the main theorem}
Inspired by the work of Loh~\cite{Loh2015}, we use the
following quantitative form of the graph removal lemma
due to Fox~\cite{Fox2011}.

\begin{lemma}～\cite{Fox2011}
\label{lem:removal}
For every $0<\eps<1/2$, there exists $\delta=\delta(\eps)>0$
such that any graph on $n$ vertices containing at most
$\delta n^4$ copies of $K_4$ can be made $K_4$-free by
removing at most $\eps n^2$ edges. Moreover,
$\delta^{-1}$ is bounded by a tower of twos of height
$O(\log(1/\eps))$.
\end{lemma}

\begin{proof}[Proof of Theorem~\ref{thm:main}]
Let $\V{v}_1,\ldots,\V{v}_n\in\R^2$ be any sequence
satisfying the conditions above, and let $t$ be the largest
size of a sign-pattern-free subset of $[n]$.
Consider the four-partite graph $G$ constructed above.
Let $|V(G)|=4t$ and set \(\eps=\frac{n}{32t^2}.\)
By Lemma~\ref{lem:disjointK4}, the graph $G$ contains
$n$ pairwise edge-disjoint copies of $K_4$. Thus, We must remove at
least $n$ edges to make $G$ $K_4$-free.
Since
$\eps(4t)^2=n/2$, the quantitative removal lemma
implies that $G$ contains more than $\delta(\eps)(4t)^4$
copies of $K_4$. On the other hand, by
Lemma~\ref{lem:K4count}, the number of copies of $K_4$
in $G$ is at most $4nt$. Thus,
\[
\delta(\eps)<\frac{4nt}{(4t)^4}
=\frac{n}{64t^3}\le\frac{1}{64t}.
\]

Since $\delta(\eps)^{-1}$ is bounded by a tower of twos
of height $O(\log(1/\eps))$, taking iterated logarithms gives
\(\log\frac{32t^2}{n} =\log\frac{1}{\eps} \ge c_0\log^*t-O(1)\)
for some absolute constant $c_0>0$.
Thus, we obtain that
\(t=\Omega\left(\sqrt n\exp(c\log^*n)\right)\)
for some absolute constant $c>0$.

Since this bound holds uniformly for all such sequences, our result follows.
\end{proof}

\section{Further remarks}
The main result of this paper also implies an lower bound for the problem studied by Loh~\cite{Loh2015}. Consider a three-coloring of the edges of the complete graph $K_n$ with vertex set $[n]$. A path is called monotone if its vertices appear in increasing order. Let $f(n)$ denote the largest integer such that every such coloring contains a monotone path on at least $f(n)$ vertices using at most two colors.  Using the connection established by Tidor, Wang, and Yang~\cite{TidorWangYang2016}, our result implies \(f(n)=\Omega\left(\sqrt n\exp(c\log^*n)\right)\). This recovers a lower bound of the same form as Loh's result. We note that Gowers and Long~\cite{GowersLong2021} later proved the stronger bound \(f(n)=\Omega(n^{1/2+\epsilon})\) for some absolute constant $\epsilon>0$.

Finally, a natural direction for future research is to obtain a polynomial improvement over the square-root lower bound, namely,
\(m(n,2)=\Omega(n^{1/2+\epsilon})\)
for some absolute constant $\epsilon>0$.

\section*{Acknowledgement}
The author would like to thank Zixiang Xu, Yuan Chang, Yinluo Zheng, Zhitao Wang and Zhen You for helpful discussions.

\bibliographystyle{abbrv}
\bibliography{S.T}
\end{document}